\documentclass[11pt,a4paper]{article}
\usepackage[top=27mm, bottom=27mm, =22mm, right=22mm]{geometry}
\usepackage{amsthm,amsmath,amssymb}
\usepackage{mathrsfs}
\usepackage{multirow}
\usepackage{amsthm}
\usepackage{microtype}
\usepackage{hyperref}
\usepackage[capitalize]{cleveref}
\usepackage{verbatim}
\usepackage{xcolor}

\newtheorem{theorem}{Theorem}[section]
\newtheorem{lemma}[theorem]{Lemma}

\newtheorem{corollary}[theorem]{Corollary}
\newtheorem{conjecture}[theorem]{Conjecture}

\newtheorem{claim}[theorem]{Claim}

\DeclareMathOperator{\wt}{wt}
\DeclareMathOperator{\im}{im}
\newcommand{\F}{\mathbb F}
\newcommand{\E}{\mathbb E}
\newcommand{\M}{\mathcal M}

\begin{document}

\title{The minimum density of binary covering codes}
\author{Miao Liu\thanks{Research Center for Mathematics and Interdisciplinary Sciences, Shandong University, Qingdao, China. Email: \texttt{liumiao10300403@163.com}.}
}
\date{}
\maketitle

\begin{abstract}
\noindent Let $K(n,R)$ denote the minimum size of a binary code of length $n$ and covering radius at most $R$. We give a transfer argument showing that, for every fixed integer $R\ge1$,
$$\mu(R)=\lim_{n\to\infty}\frac{K(n,R)V(n,R)}{2^n}=1,$$
where $V(n,R)$ is the volume of a Hamming ball of radius $R$ in $\{0,1\}^n$. 
\end{abstract}

\maketitle

\section{Introduction}\label{sec:intro}
Let $Q_n$ denote the set of binary words of length $n$. For $x,y\in Q_n$, the Hamming distance $d_H(x,y)$ is the number of coordinates in which $x$ and $y$ differ. A code $C\subseteq Q_n$ has \emph{covering radius at most $R$} if every word in  $Q_n$ lies within Hamming distance $R$ of some codeword in $C$. Let $K(n,R)$ be the minimum size of such a code. Each Hamming ball of radius $R$ in $Q_n$ contains $V(n,R)=\sum_{i=0}^R\binom ni$ words, where $\binom ni=0$ for $i>n$. Since the balls of radius $R$ centered at the codewords of $C$ cover $Q_n$, we obtain the \emph{sphere-covering bound}
$$K(n,R)\ge\frac{2^n}{V(n,R)}.$$
We define the \emph{minimum covering density} by
$$\mu(n,R)=\frac{K(n,R)V(n,R)}{2^n}.$$

Covering codes arise in data compression \cite{CKMS85,CLLM97} and in the design of codes for write-once memories \cite{CGM86,ZC91}. In 1960, Gorenstein, Peterson and Zierler \cite{GPZ60} showed that the binary double-error-correcting BCH code has covering radius three. In 1973, Delsarte \cite{Delsarte73} bounded the covering radius of a linear code by the number of distinct nonzero weights in its dual.

For fixed $R$, a natural question is whether the sphere-covering bound is asymptotically tight as $n$ tends to infinity through all positive integers. Following Krivelevich, Sudakov and Vu \cite{KSV03}, let
$$\mu^*(R)=\limsup_{n\to\infty}\mu(n,R).
$$
Cohen, Honkala, Litsyn and Lobstein \cite[Chapter~12]{CHLL97} proposed the following conjecture, restated in \cite[Conjecture~1.1]{KSV03}.

\begin{conjecture}\label{conj:covering}
For every fixed integer $R\ge1$, we have $\mu^*(R)=1$.
\end{conjecture}

For $R=1$, Hamming codes \cite{Hamming50} attain the sphere-covering bound at lengths $2^j-1$. Kabatiansky and Panchenko \cite{KP88} proved that $\mu(n,1)\to1$ as $n\to\infty$ through all positive integers. For $R=2$, a construction of Struik \cite[Construction~4.24]{Struik94} gives $\liminf_{n\to\infty}\mu(n,2)=1$. %Kohlmeyer and Kruer \cite{KK26} obtained the same result for binary linear codes.
For general $R$, Cohen, Honkala, Litsyn and Lobstein \cite[Theorem~12.4.3]{CHLL97} proved that $\mu^*(R)\le 2^R R^R(R+1)/R!$. Krivelevich, Sudakov and Vu \cite[Corollary~1.4]{KSV03} improved this bound to
$$\mu^*(R)\le e(R\log R+\log R+\log\log R+2)$$
for all $R\ge 3$. More recently, Shapiro \cite[Corollary~1.2]{Shapiro26} showed that $\mu^*(R)\le (1+o(1))R\log R$ as $R\to\infty$. 

A closely related problem concerns binary linear covering codes. Let $\mu_{\rm lin}(n,R)$ denote the minimum of $|C|V(n,R)/2^n$ over all binary linear codes $C\le\F_2^n$ of covering radius at most $R$. Following Green \cite[Problem~40]{GreenProblems}, let
$$f(R)=\liminf_{n\to\infty}\mu_{\rm lin}(n,R).$$
Green asked whether $f(R)\to\infty$ as $R\to\infty$. Hamming codes give $f(1)=1$. Kohlmeyer and Kruer~\cite{KK26} proved that $f(2)=1$ in a preprint available on Kruer's website. The preprint posted on GitHub~\cite{Jzzz123}, proves $f(R)=1$ for every fixed $R\ge 1$ and that the set of subsequential limits of $\mu_{\rm lin}(n,R)$ as $n\to\infty$ is precisely $[1,2]$. A Lean 4 proof of $f(R)=1$ is also available in~\cite{GreenLean26}. 

\subsection{Main results}
For every fixed integer $R\ge 1$, the identity $f(R)=1$ implies that
$$\liminf_{n\to\infty}\mu(n,R)=1.$$
Thus, the sphere-covering bound is asymptotically sharp along a sequence of lengths. Our main result shows that, without the linearity restriction, the sphere-covering bound is indeed asymptotically sharp as $n$ tends to infinity through all positive integers, thereby settling Conjecture~\ref{conj:covering}. 

\begin{theorem}\label{thm:main}
For every fixed integer $R\ge1$,
$$\mu(R):=\lim_{n\to\infty}\mu(n,R)=1.$$
\end{theorem}

Theorem~\ref{thm:main} has also been proved independently in~\cite{Hexagon26,Nilsson26}. Our main contribution is the following transfer theorem. Suppose that a collection of Hamming spheres of radius $R$ covers all but a small fraction of the points of $Q_m$. The theorem shows how to use this collection to cover the entire cube $Q_n$ by Hamming balls of the same radius for every sufficiently large $n$.

For $A\subseteq Q_m$, let
$$B_R(A)=\{x\in Q_m:d_H(x,a)=R\text{ for some }a\in A\}.$$
Thus $B_R(A)$ is the union of the Hamming \emph{spheres} of radius exactly $R$ centered at the members of $A$.

\begin{theorem}\label{thm:transfer}
If $m\ge R\ge1$, $A\subseteq Q_m$ and $0< \delta< 1$, then
\begin{equation}\label{eq:transfer}
    \mu^*(R)\le \frac{1}{(1-\delta)^R}\cdot\frac{m^R|A|}{R!\,2^m}+\frac{R^R}{R!\,\delta^R}\left(1-\frac{|B_R(A)|}{2^m}\right).
\end{equation}
\end{theorem}
The right-hand side consists of two terms with distinct roles. The first term depends on the normalized size of the auxiliary set $A$, while the second measures the proportion of points in $\{0,1\}^m$ that are not contained in any sphere of radius exactly $R$ centered at an element of $A$. The parameter $\delta$ balances these two contributions. In particular, if $|A|$ is close to the sphere-covering bound and $B_R(A)$ covers almost all of $\{0,1\}^m$, then $\mu^*(R)$ is close to one. 

Applying Theorem~\ref{thm:transfer} to minimum coverings along a sequence of lengths $m$ for which $\mu(m,R)$ approaches its limit inferior, we obtain the following corollary.

\begin{corollary}\label{cor:limit}
For every fixed integer $R\ge1$, the limit
$$\mu(R)=\lim_{n\to\infty}\mu(n,R)$$
exists and is finite.
\end{corollary}

Theorem~\ref{thm:main} now follows immediately from Corollary~\ref{cor:limit} and the recent solution of Green's problem $\liminf_{n\to \infty}\mu_{\rm lin}(n,R)= 1$. Indeed, since $\mu(n,R)\le \mu_{\rm lin}(n,R)$ for every $n$, 
$$1\le\mu(R)=\liminf_{n\to\infty}\mu(n,R)\le\liminf_{n\to\infty}\mu_{\rm lin}(n,R)=1.$$

We also give a direct proof of Theorem~\ref{thm:main}. By Theorem~\ref{thm:transfer}, it suffices to find a sequence of lengths $m\to \infty$ for which $(1+o(1))2^m/\binom{m}{R}$ spheres of radius $R$ cover all but $o(2^m)$ words. We prove the following slightly stronger result.

\begin{theorem}\label{thm:almost}
For every fixed integer $R\ge1$, there are positive integers $m_j\to\infty$ and binary linear codes
$A_j\le \F_2^{m_j}$ such that
\begin{equation}\label{eq:as-goal}
    \frac{m_j^R|A_j|}{R!\,2^{m_j}}\longrightarrow 1
    \quad\text{and}\quad
    \frac{|B_R(A_j)|}{2^{m_j}}\longrightarrow 1.
\end{equation}
\end{theorem}

Note that Theorem~\ref{thm:almost} only requires the spheres centered at the codewords of $A_j$ to cover a proportion $1-o(1)$ of the cube. %In Appendix~\ref{sec:linear-covering}, we show how to modify the construction to obtain binary linear covering codes of covering radius at most $R$ whose covering densities tend to one, thereby giving a proof of $f(R)=1$. 

\noindent\textbf{Organization.} In Section~\ref{sec:prelim}, we collect some preliminary results that will be used throughout the paper. In Section~\ref{sec:transfer}, we prove Theorem~\ref{thm:transfer} and deduce Corollary~\ref{cor:limit}. In Section~\ref{sec:almost-spheres}, we construct the codes in Theorem~\ref{thm:almost} and complete the proof of Theorem~\ref{thm:main}. %Finally, in Appendix~\ref{sec:linear-covering}, we show how to modify this construction to obtain asymptotically optimal binary linear covering codes, thereby giving a proof of $f(R)=1$. 

\section{Preliminaries}\label{sec:prelim}

For a positive integer $m$, let $[m]=\{1,\ldots,m\}$ and let $\binom{[m]}R$ denote the family of all $R$-subsets of $[m]$. For finite sets $I$ and $X$, we write $X^I$ for the set of tuples $(x_i)_{i\in I}$ with $x_i\in X$. When discussing linear codes, we identify $Q_m$ with $\F_2^m$. For a prime power $q$, let $\F_q$ denote the field of order $q$. The Hamming weight $\wt(x)$ of a word $x$ is the number of its nonzero coordinates. All logarithms are natural.

Throughout the paper, $R$ is fixed. The constants implicit in $O_R(\cdot)$ and $\Theta_R(\cdot)$ may depend on $R$. We use the elementary estimate
\begin{equation}\label{eq:volume}
    V(m,R)=\frac{m^R}{R!}+O_R(m^{R-1}),
\end{equation}
as $m\to\infty$. 

\subsection{A product bound}
We recall the direct product construction for covering codes \cite[Section~4.3]{Struik94}. Together with the result of Kabatiansky and Panchenko \cite{KP88}, it gives the following bound. We use this bound in the proof of Theorem~\ref{thm:transfer} to estimate the contribution of the last block of coordinates. 

\begin{lemma}\label{lem:product-bound}
For every fixed integer $R\ge1$, we have
$\mu^*(R)\le R^R/R!$.
\end{lemma}

\begin{proof}
For each sufficiently large $n$, choose positive integers $n_1,\ldots,n_R$ that differ by at most one and satisfy $\sum_{i=1}^R n_i=n$. For each $i\in[R]$, let $C_i\subseteq Q_{n_i}$ be a minimum radius-one covering. Under the natural identification $Q_n=\prod_{i=1}^R Q_{n_i}$, the Cartesian product $\prod_{i=1}^R C_i$ is a covering of $Q_n$ with radius at most $R$. Consequently, $$K(n,R)\le \prod_{i=1}^R K(n_i,1).$$
Since $V(n_i,1)=n_i+1$ and  $K(n_i,1)=\frac{2^{n_i}\mu(n_i,1)}{V(n_i,1)}$, 
it follows that
\begin{equation}\label{eq:uniform}
\mu(n,R)\le V(n,R)\prod_{i=1}^R\frac{\mu(n_i,1)}{n_i+1}.
\end{equation}
As $n\to\infty$, we have $n_i\to\infty$ and $n_i\sim n/R$ for every $i\in[R]$. By \cite{KP88}, $\mu(n_i,1)\to1$. Taking the limit superior in \eqref{eq:uniform} and using \eqref{eq:volume}, we obtain
\[
\begin{aligned}
\mu^*(R)\le \limsup_{n\to\infty}
V(n,R)\prod_{i=1}^R
\frac{\mu(n_i,1)}{n_i+1}=\frac{R^R}{R!},
\end{aligned}
\]
completing the proof. 
\end{proof}

\subsection{Coloring the square of the hypercube}\label{subsec:coloring}
In the proof of Theorem~\ref{thm:transfer}, we need a coloring of $Q_t$ in which the $t$ neighbors of any vertex receive distinct colors. Since any two distinct neighbors of a vertex in the $t$-dimensional hypercube are at Hamming distance two, this naturally leads us to consider the square of the hypercube. 

Let $G_t$ denote the $t$-dimensional hypercube graph on $Q_t$, and let $G_t^2$ be its square. Thus, two distinct vertices are adjacent in $G_t^2$ if and only if their Hamming distance is at most two. Write $\chi(G_t^2)$ for
its chromatic number.

\begin{theorem}[{\"O}sterg{\aa}rd {\cite{Ost04}}]
\label{thm:coloring}
As $t\to\infty$, we have
$$\chi(G_t^2)=(1+o(1))t.$$
\end{theorem}

\subsection{A parity-check formulation}

The following lemma expresses the size of $B_R(A)$ in terms of sums of $R$ columns of a parity-check matrix of $A$.

\begin{lemma}\label{lem:reduction}
Let $A\le\F_2^m$ be a binary linear code of codimension $t$, and let $P$ be a $t\times m$ parity-check matrix of $A$ with columns $v_1,\ldots,v_m\in G=\F_2^t$.
For $1\le R\le m$, let
$$\mathcal D_R(P)=\left\{\sum_{i\in S}v_i: S\in\binom{[m]}R\right\}.$$
Then $|A|=\frac{2^m}{|G|}$ and 
$$\frac{|B_R(A)|}{2^m}=\frac{|\mathcal D_R(P)|}{|G|}.$$
\end{lemma}

\begin{proof}
The first identity follows immediately from
$\dim A=m-t$. For $S\subseteq[m]$, let
$\mathbf{1}_S\in\F_2^m$ denote the characteristic vector of $S$.
Since $P$ is a parity-check matrix of $A$, for every
$x\in\F_2^m$ we have
\begin{align*}
    x\in B_R(A)
    &\iff x+\mathbf{1}_S\in A
        \text{ for some }S\in\binom{[m]}R\\
    &\iff Px^\top=P\mathbf{1}_S^\top
        \text{ for some }S\in\binom{[m]}R\\
    &\iff Px^\top\in\mathcal D_R(P).
\end{align*}
Since $P$ has rank $t$, for every $y\in G$ the equation
$Px^\top=y$ has exactly $2^{m-t}$ solutions. Hence
$$
    |B_R(A)|=2^{m-t}|\mathcal D_R(P)|,
$$
which proves the second identity.
\end{proof}

\subsection{McDiarmid's inequality}
In Section~\ref{subsec:as-labels}, we use the bounded differences inequality to estimate the size of a maximum matching.

\begin{lemma}[McDiarmid {\cite{McD89}}]\label{lem:McDiarmid}
Let $Z_1,\ldots,Z_N$ be independent random variables taking values in finite sets $\Omega_1,\ldots,\Omega_N$, respectively.
Let $g:\prod_{i=1}^N\Omega_i\to\mathbb R$ be a function such that changing the $i$th coordinate alone changes the value of $g$ by at most $c_i$, where $c_i>0$. Then, for $Z=(Z_1,\ldots,Z_N)$ and every $t>0$,
$$\Pr\bigl(g(Z)\le \E g(Z)-t\bigr)\le \exp\left(-\frac{2t^2}{\sum_{i=1}^N c_i^2}\right).$$
\end{lemma}

\section{Proofs of Theorem~\ref{thm:transfer} and Corollary~\ref{cor:limit}}\label{sec:transfer}

\subsection{Proof of Theorem~\ref{thm:transfer}}Fix $R,m,A$ and $\delta$ as in the statement of the theorem. We first prove the finite bound~\eqref{eq:density} for arbitrary integers $t,k\ge1$ and $n=mt+k$. Identify $Q_n$ with $(Q_t)^m\times Q_k$. For $x=(x_1,\ldots,x_m)\in (Q_t)^m$, define
\[
\pi(x)=(\wt(x_1)\bmod 2,\ldots,\wt(x_m)\bmod 2).
\]
For any prescribed parity vector, the first $t-1$ bits of each block can be chosen freely and its last bit is then determined. Thus every element of $Q_m$ has exactly $2^{m(t-1)}$ preimages under $\pi$. In particular,
\begin{equation}\label{eq:preimages}
|\pi^{-1}(A)|=|A|2^{mt-m},
\qquad |\pi^{-1}(B_R(A))|=|B_R(A)| 2^{mt-m}.
\end{equation}

Let $q$ be an integer such that
\[
q\ge\chi(G_t^2)\quad\text{and}\quad \gcd(q,(m-1)!)=1.
\]
Then every difference $j-i$ with $1\le i<j\le m$ is a unit modulo $q$. A vertex and its $t$ neighbors form a clique in $G_t^2$, so $q\ge t+1$. Fix a proper coloring $\varphi:Q_t\to\mathbb Z/q\mathbb Z$ of $G_t^2$. For $x\in (Q_t)^m$, define its syndrome
\[
\sigma(x)=\left(\sum_{i=1}^m i^\ell \varphi(x_i)\right)_{\ell=0}^{R-1}\in(\mathbb Z/q\mathbb Z)^R.
\]
For each $s\in(\mathbb Z/q\mathbb Z)^{R}$, let
\[
C_s:=\{x\in (Q_t)^m:\pi(x)\in A,\ \sigma(x)=s\}.
\]
The nonempty sets $C_s$ partition $\pi^{-1}(A)$, so \eqref{eq:preimages} gives
\begin{equation}\label{eq:Cs}
    \sum_s |C_s|=|A|2^{mt-m},
\end{equation}
where all sums over $s$ are taken over $(\mathbb Z/q\mathbb Z)^{R}$.

For each $s$, let $U_s$ be the set of words left uncovered by the balls of radius $R$ centered at the members of $C_s$. Thus
\[
U_s=\{x\in (Q_t)^m:d_H(x,c)>R \text{ for every }c\in C_s\}.
\]
In particular, if $C_s=\emptyset$, then $U_s=(Q_t)^m$.
\begin{claim}\label{cla:counting}
For every $x\in\pi^{-1}(B_R(A))$, there are at least $t^R$ distinct
syndromes $s\in(\mathbb Z/q\mathbb Z)^R$ for which some $y\in C_s$
satisfies $d_H(x,y)=R$.
\end{claim}
\begin{proof}[Proof of Claim~\ref{cla:counting}]
Fix $x\in\pi^{-1}(B_R(A))$. By the definition
of $B_R(A)$, there exists $a\in A$ such that $\pi(x)$ and $a$ differ in exactly $R$ positions, say $i_1<i_2<\cdots<i_R$. By flipping one bit in each of the blocks $x_{i_1},\ldots,x_{i_R}$, we obtain $t^R$ distinct words $y\in (Q_t)^m$ satisfying $d_H(x,y)=R$ and $\pi(y)=a$.

It remains to show that their syndromes are distinct. For each $r\in[R]$, let
\[
\Delta_r=\varphi(y_{i_r})-\varphi(x_{i_r})\in\mathbb Z/q\mathbb Z
\]
be the color increment in block $i_r$. The $t$ possible choices for $y_{i_r}$ are pairwise at distance two. Since $\varphi$ is proper on $G_t^2$, these choices give distinct values of $\Delta_r$. Consequently, independent choices in the $R$ blocks give $t^R$ distinct tuples $(\Delta_1,\ldots,\Delta_R)$.

By the definition of the syndrome,
\[
\sigma(y)-\sigma(x)
=\left(\sum_{r=1}^R i_r^\ell\Delta_r\right)_{\ell=0}^{R-1}.
\]
The linear map
\[
\Phi:(\mathbb Z/q\mathbb Z)^R\longrightarrow(\mathbb Z/q\mathbb Z)^R,
\quad
(\Delta_1,\ldots,\Delta_R)\longmapsto
\left(\sum_{r=1}^R i_r^\ell\Delta_r\right)_{\ell=0}^{R-1}
\]
is invertible. Its matrix is the Vandermonde matrix
$V=(i_r^\ell)_{0\le\ell\le R-1,\,1\le r\le R}$, whose determinant is
\[
\det V=\prod_{1\le r<\ell\le R}(i_\ell-i_r).
\]
Since $\gcd(i_\ell-i_r,q)=1$ for every $1\le r<\ell\le R$, this determinant is a unit modulo $q$, even when $q$ is composite. For $R=1$, the empty product equals one. The adjugate formula now gives an inverse for $V$ over $\mathbb Z/q\mathbb Z$. Hence distinct tuples of color increments give distinct syndrome differences, and the $t^R$ words $y$ have distinct syndromes. Each $y$ belongs to $C_{\sigma(y)}$ because $\pi(y)=a$. This proves the claim.
\end{proof}

By \eqref{eq:preimages}, there are $|B_R(A)|2^{mt-m}$ points to which Claim~\ref{cla:counting} applies, each belonging to at most $q^R-t^R$ of the sets $U_s$. Every other point belongs to at most $q^R$ such sets. Counting pairs $(x,s)$ with $x\in U_s$ gives
\begin{align}\label{eq:Us}
\sum_s |U_s|&\leq |B_R(A)|2^{mt-m}(q^R-t^R)+(2^{mt}-|B_R(A)|2^{mt-m})q^R \notag\\
&=2^{mt}\left(q^R-\frac{|B_R(A)|}{2^m} t^R\right).
\end{align}

Let $D\subseteq Q_k$ be a minimum covering by balls of radius $R$. Then $|D|=K(k,R)=\mu(k,R)2^k/V(k,R)$. For each $s\in(\mathbb Z/q\mathbb Z)^R$, define
\[
\mathcal C_s=(C_s\times Q_k)\cup(U_s\times D).
\]
The code $\mathcal C_s$ has covering radius at most $R$ in $Q_n$. To see this, fix $(x,y)\in (Q_t)^m\times Q_k$. If $x\notin U_s$, choose $c\in C_s$ with $d_H(x,c)\leq R$. Then $(c,y)\in\mathcal C_s$ is within distance $R$ of $(x,y)$. If $x\in U_s$, choose $z\in D$ with $d_H(y,z)\leq R$, so that $(x,z)\in\mathcal C_s$ is within distance $R$ of $(x,y)$. By definition, $C_s\cap U_s=\emptyset$. The two Cartesian products defining $\mathcal C_s$ are therefore disjoint, so
\[
K(n,R)\leq |\mathcal C_s|=2^k|C_s|+|D||U_s|.
\]
Summing over all $s$ and using \eqref{eq:Cs} and \eqref{eq:Us}, we obtain
\begin{align*}
q^R K(n,R)&\leq 2^k\sum_s |C_s|+|D|\sum_s |U_s|\\
&\leq |A|2^{n-m}+\mu(k,R)\frac{2^n}{V(k,R)}\left(q^R-\frac{|B_R(A)|}{2^m}t^R\right).
\end{align*}
Multiplying by $V(n,R)/(q^R 2^n)$ yields
\begin{equation}\label{eq:density}
\mu(n,R)\leq \frac{|A|V(n,R)}{2^m q^R}+\mu(k,R)\frac{V(n,R)}{V(k,R)}\left(1-\frac{|B_R(A)|}{2^m}\left(\frac{t}{q}\right)^R\right).
\end{equation}
We have averaged the sum $2^k|C_s|+|D|\,|U_s|$ over all $q^R$ syndromes. Thus some $s$ gives a code $\mathcal C_s$ whose density is at most the right-hand side of~\eqref{eq:density}.

We now choose $t=\lfloor(1-\delta)n/m\rfloor$ and $k=n-mt$. Both are positive for all sufficiently large $n$. Choose the smallest $q\ge\chi(G_t^2)$ with $q\equiv1\pmod{m!}$. This choice satisfies the coprimality condition above. Since $0\le q-\chi(G_t^2)<m!$ and $m$ is fixed, Theorem~\ref{thm:coloring} gives $q/t\to1$. As $n\to\infty$ with $R$, $m$ and $\delta$ fixed, we have
\[
q\sim t\sim\frac{(1-\delta)n}{m},\quad
k\sim\delta n,\quad V(n,R)\sim\frac{n^R}{R!}.
\]
Since $k\to \infty$, Lemma~\ref{lem:product-bound} gives
$$\limsup_{n\to\infty}\mu(k,R)\le \frac{R^R}{R!}.$$
The factor multiplying $\mu(k,R)$ in~\eqref{eq:density} is nonnegative and converges to $\delta^{-R}(1-|B_R(A)|/2^m)$. Taking the limit superior in \eqref{eq:density} therefore gives
\begin{align*}
\mu^*(R)=\limsup_{n\to\infty}\mu(n,R)\le \frac{m^R|A|}{R!\,2^m(1-\delta)^R}+\frac{R^R}{R!\,\delta^R}\left(1-\frac{|B_R(A)|}{2^m}\right).
\end{align*}
This completes the proof of Theorem~\ref{thm:transfer}.

\subsection[Existence of the limit]{Proof of Corollary~\ref{cor:limit}}
By the sphere-covering bound and Lemma~\ref{lem:product-bound}, we have
$$1\le \liminf_{n\to\infty}\mu(n,R)\le \limsup_{n\to\infty}\mu(n,R)\le \frac{R^R}{R!}.$$
In particular, the limit inferior $L=\liminf_{n\to\infty}\mu(n,R)$ is finite. Choose a sequence $m_j\to\infty$ with $m_j\ge R$ such that $\mu(m_j,R)\to L$, and let $A_j\subseteq Q_{m_j}$ be a minimum radius-$R$ covering, so that $|A_j|=K(m_j,R)$. Every word outside $B_R(A_j)$ must be within distance $R-1$ of some element of $A_j$. Therefore
\[
1-\frac{|B_R(A_j)|}{2^{m_j}}\le \frac{|A_j|V(m_j,R-1)}{2^{m_j}}= \mu(m_j,R)\frac{V(m_j,R-1)}{V(m_j,R)}=O_R(m_j^{-1}).
\]
Here $\mu(m_j,R)$ stays bounded and $V(m_j,R-1)/V(m_j,R)\sim R/m_j$ by~\eqref{eq:volume}, with $V(m_j,0)=1$ when $R=1$. Moreover, since $V(m_j,R)\sim m_j^R/R!$,
\[
\frac{m_j^R|A_j|}{R!\,2^{m_j}}
=\mu(m_j,R)\frac{m_j^R}{R!\,V(m_j,R)}
=(1+o(1))\mu(m_j,R)\longrightarrow L.
\]

Fix $0<\delta<1$. Applying Theorem~\ref{thm:transfer} with $m=m_j$ and $A=A_j$, and then letting $j\to\infty$, gives
\[
\mu^*(R)\le \frac{L}{(1-\delta)^R}.
\]
Letting $\delta\downarrow0$ yields $\mu^*(R)\le L$. Consequently,
\[
\liminf_{n\to\infty}\mu(n,R)=\limsup_{n\to\infty}\mu(n,R)=L,
\]
and hence the limit exists and is finite. The limit superior in $n$ was taken separately for each $m_j$, so no uniformity in $m_j$ is needed.

\section{Almost coverings by Hamming spheres}\label{sec:almost-spheres}
In this section, we prove Theorem~\ref{thm:almost}. By Lemma~\ref{lem:reduction}, it suffices to construct, along a sequence of lengths $m\to\infty$, a $t\times m$ binary matrix $P$ of full rank such that
\begin{equation}\label{eq:reduction}
|G|\sim\frac{m^R}{R!}\quad\text{and}\quad|\mathcal D_R(P)|\sim |G|,
\end{equation}
where $G=\F_2^t$. The second condition says that all but $o(|G|)$ elements of $G$ can be written as sums of $R$ columns in distinct positions. The construction uses disjoint representations and lines in a finite plane, as in~\cite{Nilsson26} and~\cite{Hexagon26}.  

\subsection{The construction}\label{subsec:construction}
In this section $q=2^j$ with $j\to\infty$. We regard each vector space over $\F_q$ as a vector space over $\F_2$. For $R=1$, take $m=q$ and $G=\F_q$, and use each element of $G$, including zero, once as a column. We fix a binary basis of $G$ when writing its elements as columns of $P$. 

For the rest of the construction, assume that $R\ge2$. Let
\begin{equation}\label{eq:as-parameters}
    \begin{gathered}
        H=\F_q^R,\qquad h=|H|=q^R,\qquad M=\left\lceil\left(1+\frac{1}{\log q}\right)(R!\,hq)^{1/R}\right\rceil,\\
        X=(\F_q^2)^H,\qquad k=2(R-1)h+1,\qquad m=Mq^{2h}.
    \end{gathered}
\end{equation}
We divide the $m$ columns into $M$ blocks of size $|X|=q^{2h}$ and index the positions in each block by $X$. The column in position $u$ of block $i$ is of the form
\begin{equation}\label{eq:as-column}
    v_{i,u}=
    \begin{pmatrix}a_i\\ P_i(u)\\ C_i(u)\end{pmatrix}
    \in G=H\oplus X\oplus\F_q^k.
\end{equation}
Here $a_i\in H$ is the label of block $i$, and the maps $P_i:X\to X$ and $C_i:X\to\F_q^k$ are $\F_q$-linear. By \eqref{eq:as-parameters},
\begin{equation}\label{eq:as-size}
    |G|=hq^{2h+k}=hq^{2Rh+1},
    \qquad
    \frac{m^R}{R!\,|G|}=\frac{M^R}{R!\,hq}\longrightarrow 1.
\end{equation}
Fix a target $(y,x,c)\in G$, where $x=(x_z)_{z\in H}$ with $x_z\in\F_q^2$. We seek $R$ distinct blocks, indexed by a set $S\in\binom{[M]}R$, and a position $u_i\in X$ in each block $i\in S$ such that
\begin{equation}\label{eq:as-target}
    \sum_{i\in S}a_i=y,\qquad
    \sum_{i\in S}P_i(u_i)=x,\qquad
    \sum_{i\in S}C_i(u_i)=c.
\end{equation}
We first choose the labels $a_i$ so that, for each $y\in H$, we can select $q+1$ pairwise disjoint $R$-sets $S$ satisfying the first equation in \eqref{eq:as-target}. For each $y$, we assign the $q+1$ lines through the origin in $\F_q^2$ bijectively to these sets. We then choose the maps $P_i$ so that the second equation is solvable precisely when $x_y$ lies on the line assigned to $S$. Thus, if $x_y\ne0$, its direction determines which of the $q+1$ sets to use.

For each selected set $S$, the linear map in the second equation has rank $2h-1$ and its domain has dimension $2Rh$. Hence, whenever the equation is solvable, it has exactly $q^k$ solutions, where $k=2Rh-(2h-1)$. Finally, we choose the maps $C_i$ so that, for all but a vanishing proportion of the selected sets $S$, these solutions give all $q^k$ possible values of $c$, each exactly once.

\subsection{Block labels}\label{subsec:as-labels}

For labels $a_1,\ldots,a_M\in H$ and $y\in H$, let
$$\mathcal F_y:=\left\{S\in\binom{[M]}R: \sum_{i\in S}a_i=y\right\}.$$
The families $\mathcal F_y$ partition $\binom{[M]}R$. By \eqref{eq:as-parameters}, $\binom MR\sim h(q+1)$, so choosing $q+1$ members of each family uses almost all the $R$-sets. The next lemma shows that the chosen sets can be made pairwise disjoint within each family. A matching is a family of pairwise disjoint sets. Matchings belonging to different values of $y$ may use some of the same block indices. 

\begin{lemma}\label{lem:as-matchings}
For all sufficiently large $q$, there exist labels $a_1,\ldots,a_M\in H$
such that every $\mathcal F_y$ contains a matching $\M_y$ of size $q+1$.
\end{lemma}

\begin{proof}
Choose $a_1,\ldots,a_M$ independently and uniformly at random from $H$. Fix $y\in H$ and let $\nu_y$ denote the matching number of $\mathcal F_y$. For each $S\in\binom{[M]}{R}$, let $X_S$ be the indicator of the event that $S\in\mathcal F_y$ and $S$ is disjoint from every other member of $\mathcal F_y$. Clearly,
$$
\nu_y\ge \sum_{S\in\binom{[M]}{R}}X_S.
$$

Fix $S\in\binom{[M]}{R}$. We have $\Pr(S\in\mathcal F_y)=1/h$. 
Moreover, for every $T\in\binom{[M]}{R}\setminus\{S\}$, since $T\setminus S\neq\emptyset$, the sum $\sum_{i\in T}a_i$ is uniformly distributed over $\F_q^R$ even conditional on the labels $(a_i)_{i\in S}$. In particular,
$$
\Pr(T\in\mathcal F_y\mid S\in\mathcal F_y)=\frac1{h}.
$$
Since there are at most $R\binom{M-1}{R-1}$ such sets $T$ intersecting $S$, a union bound gives
$$
\begin{aligned}
\E X_S
&=\Pr(S\in\mathcal F_y)
\Pr\bigl(S\cap T=\emptyset\text{ for all }T\in\mathcal F_y\setminus\{S\}
\mid S\in\mathcal F_y\bigr)\\
&\ge \frac1{q^R}\left(1-
\sum_{\substack{T\in\binom{[M]}{R}\setminus\{S\}\\S\cap T\neq\emptyset}}
\Pr(T\in\mathcal F_y\mid S\in\mathcal F_y)\right)\\
&\ge \frac1{q^R}\left(1-\frac R{q^R}\binom{M-1}{R-1}\right).
\end{aligned}
$$
Consequently, by linearity of expectation,
$$
\begin{aligned}
\E\nu_y
&\ge \sum_{S\in\binom{[M]}{R}}\E X_S\ge \frac{\binom{M}{R}}{q^R}
\left(1-\frac R{q^R}\binom{M-1}{R-1}\right)\\
&\ge q\left(1+\frac1{\log q}\right)^R
\left(1-O_R(q^{-1/R})\right)\ge q+\frac q{\log q},
\end{aligned}
$$
where the third inequality follows from the choice of $M$ and $M^{R-1}/q^R=O_R(q^{-1/R})$, and the last holds for sufficiently large $q$ since $R\ge 2$.

To apply Lemma~\ref{lem:McDiarmid}, view $\nu_y$ as a function of the $M$ independent random labels $a_1,\ldots,a_M$. Changing $a_i$ affects only sets containing $i$, at most one of which can belong to any matching. Hence changing a single label changes $\nu_y$ by at most one. 
Since $\E\nu_y\ge q+q/\log q$, applying Lemma~\ref{lem:McDiarmid} with $c_i=1$ for every $i\in[M]$ and $t=q/\log q$ gives
$$
\begin{aligned}
\Pr(\nu_y\le q)
&\le \exp\left(-\frac{2q^2}{M(\log q)^2}\right)=\exp\left(-\Theta_R\left(\frac{q^{1-1/R}}{(\log q)^2}\right)\right)=o(q^{-R}),
\end{aligned}
$$
where the last two equalities follow from $M=\Theta_R(q^{1+1/R})$ and $R\ge2$, respectively. Taking a union bound over all $y\in H$, we obtain
$$
\Pr\bigl(\nu_y\le q\text{ for some }y\in H\bigr)
\le \sum_{y\in H}\Pr(\nu_y\le q)
\le q^R\cdot o(q^{-R})=o(1).
$$
Thus, with positive probability, $\nu_y\ge q+1$ for every $y\in H$, completing the proof. 
\end{proof}

\subsection{The maps $P_i$}
\label{subsec:as-planes}

Fix the labels and matchings given by Lemma~\ref{lem:as-matchings}.
For each $y\in H$, assign the $q+1$ lines through the origin in
$\F_q^2$ bijectively to the members of $\M_y$. Denote by $\ell_S$
the line assigned to $S$. This is well defined since $S$ determines
$y=\sum_{i\in S}a_i$.

\begin{lemma}\label{lem:as-planes}
There exist $\F_q$-linear maps $P_1,\ldots,P_M:X\to X$ such that,
for every $y\in H$ and $S\in\M_y$, the map $P_S:X^S\to X$ given by
$P_S(u)=\sum_{i\in S}P_i(u_i)$ satisfies
\begin{equation}\label{eq:as-plane}
    \im P_S=\{x\in X:x_y\in\ell_S\},
    \qquad \dim_{\F_q}\ker P_S=k.
\end{equation}
\end{lemma}

\begin{proof}
For each $i\in[M]$ and $z\in H$, let
$$
    V_{i,z}=
    \begin{cases}
        \ell_T, & \text{if }i\in T\text{ for some }T\in\M_z,\\
        \F_q^2, & \text{otherwise}.
    \end{cases}
$$
Since $\M_z$ is a matching, there is at most one such $T$. Choose
an $\F_q$-linear projection $\pi_{i,z}$ of $\F_q^2$ onto $V_{i,z}$
and define $P_i$ coordinatewise by
$$
    (P_i(u))_z=\pi_{i,z}(u_z)
    \qquad\text{for }u=(u_z)_{z\in H}\in X.
$$

Fix $y\in H$ and $S\in\M_y$. Since the coordinates of the $u_i$
can be chosen independently,
$$
    \im P_S=\sum_{i\in S}\im P_i
    =\prod_{z\in H}\left(\sum_{i\in S}V_{i,z}\right).
$$
We claim that
$$
    \sum_{i\in S}V_{i,z}=
    \begin{cases}
        \ell_S, & z=y,\\
        \F_q^2, & z\ne y.
    \end{cases}
$$
For $z=y$, we have $V_{i,y}=\ell_S$ for every $i\in S$. Suppose
that $z\ne y$. If the sum were a proper subspace of $\F_q^2$, all
the $V_{i,z}$ with $i\in S$ would have to be the same line.
Since distinct members of $\M_z$ are assigned distinct lines,
there would be a single $T\in\M_z$ containing every $i\in S$.
But $|S|=|T|=R$, so $S=T$, contrary to
$$
    \sum_{i\in S}a_i=y\ne z=\sum_{i\in T}a_i.
$$
This proves the first assertion in \eqref{eq:as-plane}.

The condition $x_y\in\ell_S$ imposes one linear constraint on $X$.
Thus $\dim_{\F_q}\im P_S=2h-1$, and the rank-nullity theorem gives
\[
    \dim_{\F_q}\ker P_S=2Rh-(2h-1)=2(R-1)h+1=k.
    \qedhere
\]
\end{proof}

It follows that if $x_y\ne0$, there is a unique $S\in\M_y$ for which $P_Su=x$ is solvable, namely the one with $\ell_S=\langle x_y\rangle$. If $x_y=0$, the equation is solvable for every $S\in\M_y$.

\subsection{The maps $C_i$}
\label{subsec:as-completion}

It remains to choose the maps $C_i$ in \eqref{eq:as-column}. We identify $X^S$ with the subspace of $X^M$ consisting of tuples
supported on $S$. Given an $\F_q$-linear map $C:X^M\to\F_q^k$,
let $C_i$ be its restriction to the $i$th copy of $X$ and let
$C_S$ be its restriction to $X^S$. Thus, by linearity, 
$$
    C_S(u)=\sum_{i\in S}C_i(u_i)
    \qquad\text{for }u=(u_i)_{i\in S}\in X^S.
$$

For $S\in\M_y$, let $K_S=\ker P_S$. We call $S$ \emph{good} if the restriction of $C_S$ to $K_S$ is an isomorphism onto $\F_q^k$. To see why this condition suffices, suppose that $P_Su_0=x$. Then the set of solutions of $P_Su=x$ is $u_0+K_S$. For a good set $S$ and any $c\in\F_q^k$, there is a unique $w\in K_S$ such that
$$
    C_Sw=c-C_Su_0.
$$
Thus $u=u_0+w$ is the unique solution of the last two equations
in \eqref{eq:as-target}.

\begin{lemma}\label{lem:as-completion}
There is an $\F_q$-linear map $C:X^M\to\F_q^k$ for which at least
a fraction $1-1/(q-1)$ of the $h(q+1)$ sets in
$\bigcup_{y\in H}\M_y$ are good.
\end{lemma}

\begin{proof}
Choose an $\F_q$-linear map $C:X^M\to\F_q^k$ uniformly at random. Fix $y\in H$ and $S\in\M_y$. By Lemma~\ref{lem:as-planes}, $\dim_{\F_q}K_S=k$. Extend a basis $w_1,\ldots,w_k$ of $K_S$ to a basis of $X^M$. Then $Cw_1,\ldots,Cw_k$ are independent, uniform random vectors in $\F_q^k$, and $S$ is good if and only if they are linearly independent.

If the first $r$ images are linearly independent, their span has $q^r$ elements. The next image lies outside this span with probability $1-q^{r-k}$. Hence
$$\Pr(S\text{ is good})=\prod_{r=0}^{k-1}(1-q^{r-k})\ge 1-\sum_{r=1}^k q^{-r}\ge 1-\frac1{q-1}.$$
By linearity of expectation, the expected number of good sets is at least $(1-1/(q-1))h(q+1)$, as needed. 
\end{proof}

\subsection{Completion of the proofs}
\begin{proof}[Proof of Theorem~\ref{thm:almost}]
For $R=1$, we have $|G|=m$ and $\mathcal D_1(P)=G$ by construction. For $A=\ker P$, both ratios in \eqref{eq:as-goal} are equal to one by Lemma~\ref{lem:reduction}.

Suppose that $R\ge2$. Fix $C$ as in Lemma~\ref{lem:as-completion} and let $P$ be the binary matrix whose columns are the vectors $v_{i,u}$ defined in \eqref{eq:as-column}, indexed by $(i,u)\in[M]\times X$. We show that
$$\frac{|\mathcal D_R(P)|}{|G|}\ge 1-\frac1{q-1}.$$

Fix $y\in H$ and let $g_y$ denote the number of good members of $\M_y$. If $g_y>0$, the corresponding lines intersect only at the origin and hence cover
$$1+(q-1)g_y\ge\frac{g_y}{q+1}\,q^2$$
points of $\F_q^2$, where the inequality follows from $g_y\le q+1$. The same lower bound holds trivially when $g_y=0$.

We claim that whenever $x_y$ lies on one of these lines, $(y,x,c)\in\mathcal D_R(P)$ for every $c\in\F_q^k$. Indeed, let $S\in\M_y$ be a good member such that $x_y\in\ell_S$. By Lemma~\ref{lem:as-planes}, there exists $u_0\in X^S$ such that $P_Su_0=x$. Since $S$ is good, $C_S$ maps the coset $u_0+\ker P_S$ bijectively onto $\F_q^k$. Thus, for every $c\in\F_q^k$, there exists $u=(u_i)_{i\in S}$ such that $P_Su=x$ and $C_Su=c$. Recalling that $\sum_{i\in S}a_i=y$, we obtain
$$\sum_{i\in S}v_{i,u_i}=\sum_{i\in S}\begin{pmatrix}
        a_i\\ P_i(u_i)\\ C_i(u_i)
    \end{pmatrix}
    =\begin{pmatrix}
        y\\ x\\ c
    \end{pmatrix}.
$$
Since these $R$ columns lie in distinct blocks, the claim follows.

For each such $x_y$, the remaining $h-1$ coordinates of $x$ and the vector $c\in\F_q^k$ can be chosen arbitrarily. Hence, among the elements of $G$ with first coordinate $y$, at least
$$\frac{g_y}{q+1}\,q^2\cdot q^{2(h-1)}\cdot q^k=\frac{g_y}{q+1}\,q^{2h+k}$$
belong to $\mathcal D_R(P)$. Summing over all $y\in H$ and recalling that $|G|=hq^{2h+k}$, we obtain
$$\frac{|\mathcal D_R(P)|}{|G|}\ge\frac{\sum_{y\in H}g_y}{h(q+1)}\ge 1-\frac1{q-1},$$
where the last inequality follows from Lemma~\ref{lem:as-completion}.

For all sufficiently large $q$, we have $|\mathcal D_R(P)|>|G|/2$. The column span of $P$ contains $\mathcal D_R(P)$, whereas every proper $\F_2$-subspace of $G$ has size at most $|G|/2$. Thus $P$ has full row rank. Let $A\le\F_2^m$ be the binary linear code with parity-check matrix $P$. By Lemma~\ref{lem:reduction} and \eqref{eq:as-size}, we have
$$\frac{m^R|A|}{R!\,2^m}=\frac{m^R}{R!\,|G|}\longrightarrow 1
    \qquad\text{and}\qquad
    \frac{|B_R(A)|}{2^m}=\frac{|\mathcal D_R(P)|}{|G|}\longrightarrow 1.$$
Taking $q=2^j$ and denoting the resulting length and code by $m_j$ and $A_j$, respectively, completes the proof. 
\end{proof}

\begin{proof}[Proof of Theorem~\ref{thm:main}]
Let $m_j$ and $A_j$ be as in Theorem~\ref{thm:almost}. Fix $0<\delta<1$ and apply Theorem~\ref{thm:transfer} to $A_j$. As $j\to\infty$, \eqref{eq:as-goal} shows that the first term on the right-hand side of \eqref{eq:transfer} tends to $(1-\delta)^{-R}$ and the second tends to zero. Hence, by the sphere-covering bound and Corollary~\ref{cor:limit},
$$1\le\mu(R)=\mu^*(R)\le(1-\delta)^{-R}.$$
Letting $\delta\downarrow0$ gives $\mu(R)=1$, as desired.
\end{proof}

\section*{Acknowledgments}

The author thanks Chong Shangguan for valuable discussions and for his help with this work. Miao Liu is supported by the Youth Student Fundamental Research Funds of Shandong University and by the National Natural Science Foundation of China under Grant Nos.~12571352 and 12231014. 

We have had a long series of discussions with ChatGPT about this problem. The proof of Theorem~\ref{thm:almost} is due to Astra 6.3. We also used ChatGPT to polish the language of the manuscript and improve the exposition. We have carefully checked all the proofs and take full responsibility for the contents of this paper.

\bibliographystyle{abbrv}
\bibliography{covering-code} 
\end{document}